\documentclass{amsart} 

\newtheorem{thm}{Theorem}[section]
\newtheorem{lem}[thm]{Lemma}
\newtheorem{prop}[thm]{Proposition}
\newtheorem{cor}[thm]{Corollary}

\theoremstyle{definition}

\newtheorem{rem}[thm]{Remark}

\newcommand{\Z}{\mathbb{Z}}

\usepackage[dvipdfmx]{graphicx}
\usepackage{longtable,caption,diagbox,amssymb,amsmath}

\begin{document}


\title[The relationship between forbidden moves and virtualized pass moves]
{The relationship between forbidden moves and virtualized pass moves}

\author{Ryuji HIGA}
\address{Institute for Promotion of Higher Education, Kobe University, 
Rokkodai-cho 1-1, Nada-ku, Kobe 657-8501, Japan}
\email{k0135354@gsuite.kobe-u.ac.jp}


\renewcommand{\thefootnote}{\fnsymbol{footnote}}





\begin{abstract}
We show that every forbidden move can be realized by a single virtualized pass-move. As a consequence, the virtualized pass-unknotting number of a virtual knot is bounded above by its forbidden unknotting number. We further prove that the difference between these two unknotting numbers can be arbitrarily large. In the appendix, we determine the forbidden unknotting numbers of several virtual knots.
\end{abstract} 


\maketitle

\section{Introduction}
\begin{figure}[htb]
\begin{center}
\includegraphics{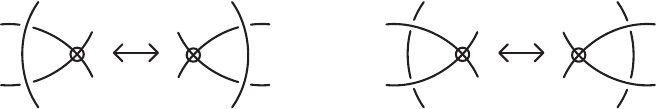}
\end{center}
\caption{Forbidden moves.}
\label{forbidden}
\end{figure}

Various local moves have been introduced in virtual knot theory. Among them, unknotting operations are particularly important, since they give rise to measures of the complexity of virtual knots. One of the most well-studied unknotting operations is the {\it forbidden move} (Figure~\ref{forbidden}). Its associated invariant, the forbidden unknotting number, has become a fundamental numerical invariant in virtual knot theory.

\begin{figure}[htb]
\begin{center}
\includegraphics{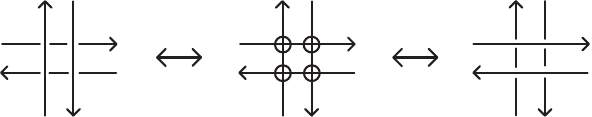}
\end{center}
\caption{Virtualized pass-moves.}
\label{pass}
\end{figure}

Recently, Nakamura, Nakanishi, Satoh, and Wada \cite{NNSW} introduced another unknotting operation, called a {\it virtualized pass-move} (or simply a {\it $vp$-move}), as shown in Figure~\ref{pass}. A $vp$-move reduces the number of classical crossings. In contrast, a forbidden move preserves the number of crossings and only rearranges their relative positions. Thus, the two operations have different effects on virtual knot diagrams.
However, the main result of this paper is that forbidden moves are contained in $vp$-moves.

\begin{thm}\label{thm1}
A forbidden move can be realized by a virtualized pass-move. 
\end{thm}

For a virtual knot $K$, the {\it forbidden unknotting number} $u_F(K)$ and the {\it virtualized pass-unknotting number} (or $vp$-unknotting number) $u_{vp}(K)$ are defined as the minimal numbers of forbidden moves and $vp$-moves, respectively, required to deform $K$ into the trivial knot.
As an immediate consequence of Theorem~\ref{thm1}, we obtain the following.

\begin{cor}\label{cor1}
For any virtual knot $K$, we have
\[ u_{vp}(K) \le u_F(K). \]
\end{cor}

The above inequality naturally raises the question of whether the gap between these two unknotting numbers can become arbitrarily large.

\begin{thm}\label{thm2}
For any positive integer $n$, there exists a virtual knot $K$ such that
$u_{vp}(K)=1$ and $u_F(K) \ge n+1$.
\end{thm}

We immediately obtain the following.

\begin{cor}
For any positive integer $n$, there exists a virtual knot $K$ satisfying
\[ u_F(K)-u_{vp}(K) \ge n. \]
\end{cor}

Therefore, $vp$-moves are strictly stronger than forbidden moves as unknotting operations.
On the other hand, the two unknotting numbers can also coincide. Indeed, we show that every positive integer can be realized as the common value of the forbidden unknotting number and the $vp$-unknotting number of a virtual knot (Proposition~\ref{prop}).

Since the forbidden unknotting number provides an upper bound for the $vp$-unknotting number, the determination of $u_F(K)$ is useful for the study of $u_{vp}(K)$. In the Appendix, we determine the forbidden unknotting numbers of several virtual knots whose values were previously unknown.

The paper is organized as follows. In Section~2, we review virtual knots, Gauss diagrams, and the necessary preliminary results on forbidden moves and $vp$-moves.
In Section~3, we introduce a new local move and use it to prove Theorem~\ref{thm1}.
In Section~4, we construct virtual knots to investigate the relationship between the forbidden unknotting number and the vp-unknotting number.
In the Appendix, we improve the tables of forbidden unknotting numbers due to Crans, Mellor, and Ganzell \cite{CMG} and Sakurai \cite{S}.

\section{Preliminaries}
\begin{figure}[htb]
\begin{center}
\includegraphics{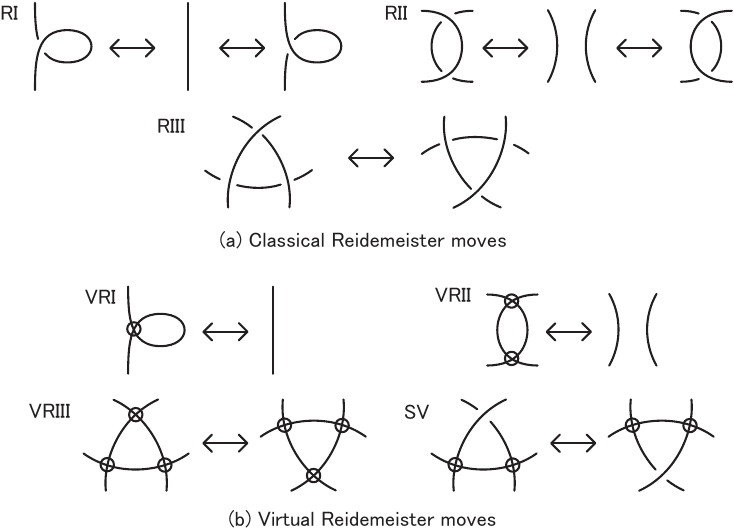}
\end{center}
\caption{Reidemeister moves for virtual knot diagrams.}
\label{VR}
\end{figure}

A virtual knot diagram is an immersion of an oriented circle in the plane equipped with an assignment of a classical or virtual crossing to each double point.
A virtual knot is an equivalence class of virtual knot diagrams modulo the generalized Reidemeister moves (Figure~\ref{VR}).

\begin{figure}[htb]
\begin{center}
\includegraphics{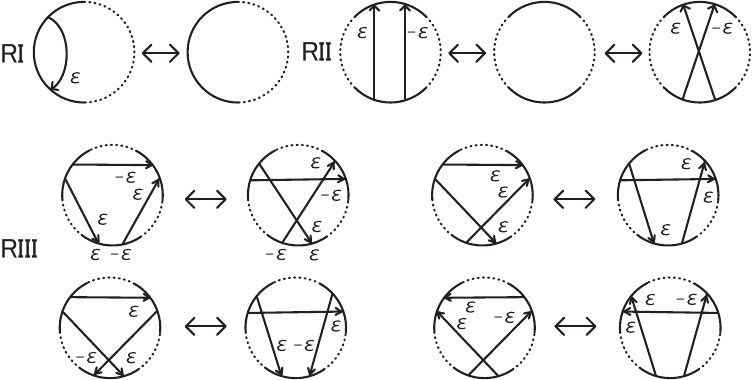}
\end{center}
\caption{Reidemeister moves for Gauss diagrams.}
\label{r}
\end{figure}

\begin{figure}[htb]
\begin{center}
\includegraphics{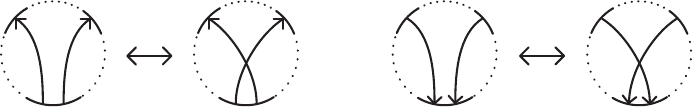}
\end{center}
\caption{Forbidden moves for Gauss diagrams.}
\label{Fchord}
\end{figure}

For a virtual knot diagram $D$, its Gauss diagram is constructed as follows. Let $S^1$ be an oriented circle corresponding to the preimage of $D$. For each classical crossing of $D$, connect the two corresponding preimages by an oriented chord directed from the overcrossing point to the undercrossing point. Each chord is assigned the sign of the corresponding crossing.
It is well known that there exists an one-to-one correspondence between virtual knots and equivalence classes of Gauss diagrams modulo Reidemeister moves.
Reidemeister moves and forbidden moves for Gauss diagrams are shown in Figures~\ref{r} and \ref{Fchord}.

For the study of forbidden moves and $vp$-moves, we review several results from \cite{NNSW, S}.

The $n$-writhe $J_n(K)$ and the odd writhe $J(K)$ of an oriented virtual knot $K$ are invariants of $K$ (cf.~\cite{ST}).
Let $G$ be a Gauss diagram of $K$. For an endpoint of a chord, we assign the sign of its chord to the terminal endpoint and the opposite sign to the initial endpoint.
For a chord $c$ of $G$, let $\gamma$ be the arc of the underlying circle from the initial point to the terminal point of $c$.
The {\it index} of $c$ is defined as the sum of the signs of the endpoints of chords on $\gamma$.
For $n \neq 0$, the sum of the signs of all chords with index $n$ is called the {\it $n$-writhe} of $K$ and denoted by $J_n(K)$.
Furthermore, the odd writhe of $K$ is defined by
\[ J(K)=\sum_{n: {\rm odd}} J_n(K). \]
Then, the odd writhe provides a lower bound for $u_{vp}(K)$.

\begin{thm}[\cite{NNSW}]\label{eqvp}
Let $K$ be a virtual knot. We have
\[ u_{vp}(K) \ge \frac{1}{2}J(K). \]
\end{thm}

Sakurai~\cite{S} obtained the following lower bound for $u_F(K)$.
The affine index polynomial is given by $n$-writhes as
\[ P_K=\sum_{n \in \Z} J_n(K)(t^{-n}-1). \]
Then we have the following.

\begin{thm}[\cite{S}]\label{sakurai}
Let $K$ be a virtual knot. Suppose that $P_K=(t-1) \sum_{m \in \Z} a_m t^m$. Then, we have
\[ u_F(K) \ge \frac{1}{2}\sum_{n \in \Z} | a_m |. \]
\end{thm}

\section{Forbidden Moves as Special Cases of $vp$-Moves}

In this section, we prove Theorem~\ref{thm1}.
For convenience, we introduce a local move that is equivalent to a $vp$-move.

\begin{figure}[htb]
\begin{center}
\includegraphics{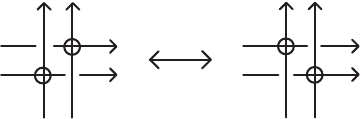}
\end{center}
\caption{A $v\sharp'$-move.}
\label{sharpd}
\end{figure}

\begin{lem}\label{lem}
A $v \sharp'$-move as shown in Figure~\ref{sharpd} is equivalent to a $vp$-move.
\end{lem}

\begin{figure}[htb]
\begin{center}
\includegraphics{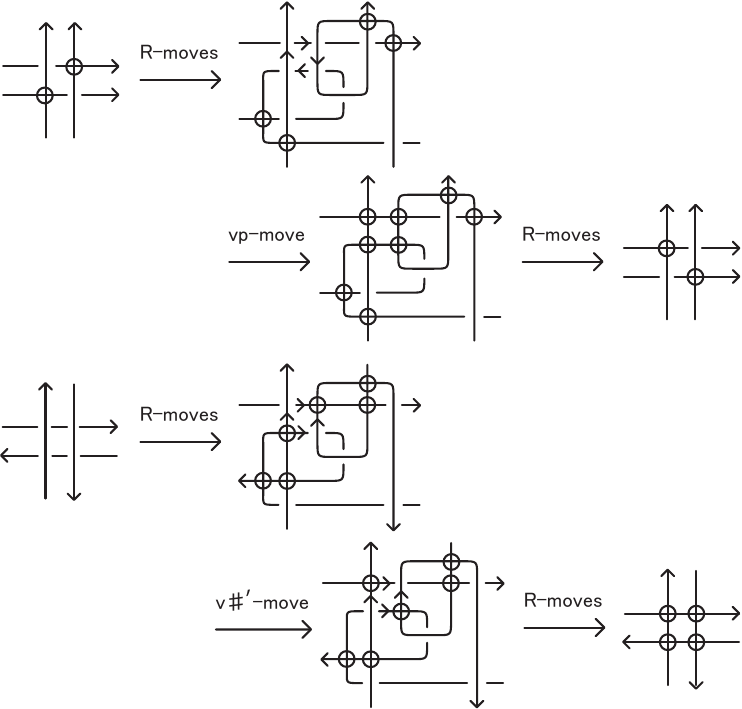}
\end{center}
\caption{The equivalence between a $\sharp'$-move and a $vp$-move.}
\label{dashpr}
\end{figure}

\begin{proof}
Figure~\ref{dashpr} shows that a $v \sharp'$-move can be realized by Reidemeister moves and a $vp$-move, and vice versa. 
In the figure, ``R-moves'' denote sequences of Reidemeister moves.
The details of the Reidemeister move sequences in Figure~\ref{dashpr} are left to the reader.
\end{proof}

\begin{figure}[htb]
\begin{center}
\includegraphics{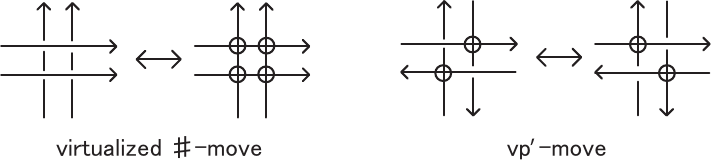}
\end{center}
\caption{A virtualized $\sharp$-move and a $vp'$-move.}
\label{sharp}
\end{figure}

\begin{rem}
We obtain a similar result for a virtualized $\sharp$-move and $vp'$-move as shown in Figure~\ref{sharp}.
By changing the orientations of some arcs in Figure~\ref{dashpr}, we can show that a virtualized $\sharp$-move is equivalent to a $vp'$-move.
\end{rem}

\begin{figure}[htb]
\begin{center}
\includegraphics{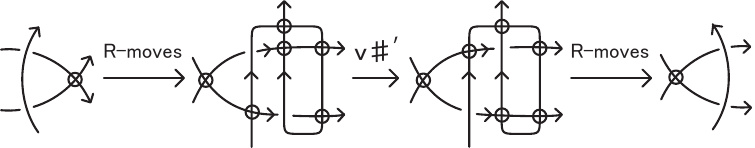}
\end{center}
\caption{A realization of a forbidden move.}
\label{pr}
\end{figure}

\begin{figure}[htb]
\begin{center}
\includegraphics{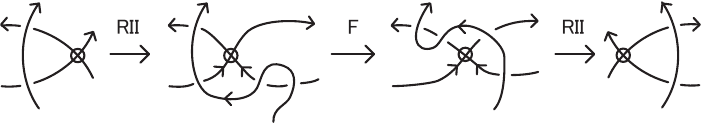}
\end{center}
\caption{Conversion of orientation types.}
\label{opori}
\end{figure}

\begin{proof}[Proof of Theorem~$\ref{thm1}$]
Figure~\ref{pr} shows that the forbidden move in the figure can be realized by Reidemeister moves and a $v\sharp'$-move.
In the figure, ``$v\sharp'$'' denotes a $v\sharp'$-move. 
Since the corresponding Gauss diagrams coincide, one can check that the diagrams before and after each sequence of Reidemeister moves in Figure~\ref{pr} represent the same virtual knot.
By Lemma~\ref{lem}, a forbidden move of this type can be realized by a $vp$-move. 

The case with the opposite crossing signs is analogous. 
The remaining orientation types can be converted to this case by the deformation as shown in Figure~\ref{opori}. 
In the figure, ``F'' denotes a forbidden move.
\end{proof}

\section{Virtual knots related to $u_{vp}$ and $u_F$}

To prove Theorem~\ref{thm2}, we construct a virtual knot with the desired properties.

\begin{proof}[Proof of Theorem~$\ref{thm2}$]
Let $K$ be a virtual knot as shown in Figure~\ref{thmknot}.

\begin{figure}[htb]
\begin{center}
\includegraphics{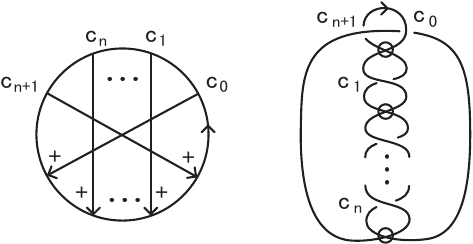}
\end{center}
\caption{Gauss diagram and virtual knot diagram of $K$ for Theorem~\ref{thm2}}
\label{thmknot}
\end{figure}

By performing the crossing change at $c_0$, we can deform $K$ into the trivial knot.
Since a crossing change can be realized by a $vp$-move \cite[Lemma~3.2]{NNSW}, we obtain $u_{vp}(K)=1$.

On the other hand, the affine index polynomial is 
\begin{align*}
P_K &= t^{n+1} -2 +t^{-n-1} \\
      &= (t-1) \big\{(t^n + t^{n-1} + \cdots +1) - (t^{-1} + t^{-2} + \cdots + t^{-n-1}) \big\}.
\end{align*}
By Theorem~\ref{sakurai}, we have $n+1 \le u_F(K).$
\end{proof}

We also investigate virtual knots for which the forbidden unknotting number and the $vp$-unknotting number coincide.

\begin{prop}\label{prop}
For any integer $m \ge 1$, there exists a virtual knot $K$ with $u_{vp}(K)=u_F(K)=m$.
\end{prop}

\begin{figure}[htb]
\begin{center}
\includegraphics{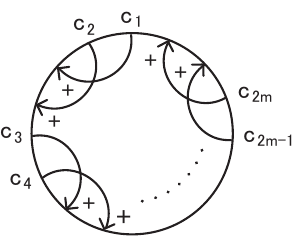}
\end{center}
\caption{Gauss diagram of $K$ for Proposition~\ref{prop}}
\label{propK}
\end{figure}

\begin{proof}
Let $K$ be a virtual knot with $2m$ classical crossings represented by the Gauss diagram as shown in Figure~\ref{propK}.
 
It is easy to see that a forbidden move and two Reidemeister moves of type RI can reduce the number of crossings by two.
By repeating this operation, we have \[ u_F(K) \le m. \]

On the other hand, since every chord has positive sign and odd index, we have 
\[ J(K)=2m. \]

By combining the above facts, Corollary~\ref{cor1}, and Theorem~\ref{eqvp}, we have
\[ m=\frac{1}{2} J(K) \le u_{vp}(K) \le u_F(K) \le m. \]
Hence,
\[ u_{vp}(K) = u_F(K) = m. \]
\end{proof}

\appendix

\section{Forbidden Unknotting Numbers of Virtual Knots}

Corollary~\ref{cor1} implies that the forbidden unknotting number provides an upper bound for the $vp$-unknotting number.
Therefore, it is worthwhile to determine forbidden unknotting numbers.
In this appendix, we improve the tables of Crans, Mellor, and Ganzell \cite{CMG} and Sakurai \cite{S} for the forbidden unknotting numbers. 
The labels and diagrams of virtual knots follow Green's notation~\cite{G}.

We first determine the forbidden unknotting numbers of several virtual knots. The results are summarized in Table~\ref{tab:exact}.

\begin{table}[htbp]
\centering
\caption{Exact values of forbidden unknotting numbers.}
\label{tab:exact}
\begin{tabular}{cc}
\hline
Virtual knot & $u_F$ \\
\hline
$3.5$ & $2$ \\
$4.13$ & $1$ \\
$4.14$ & $1$ \\
$4.19$ & $1$ \\
$4.78$ & $3$ \\
$4.86$ & $2$ \\
$4.87$ & $4$ \\
$4.91$ & $4$ \\
$4.96$ & $2$ \\
\hline
\end{tabular}
\end{table}

\begin{figure}[htb]
\begin{center}
\includegraphics{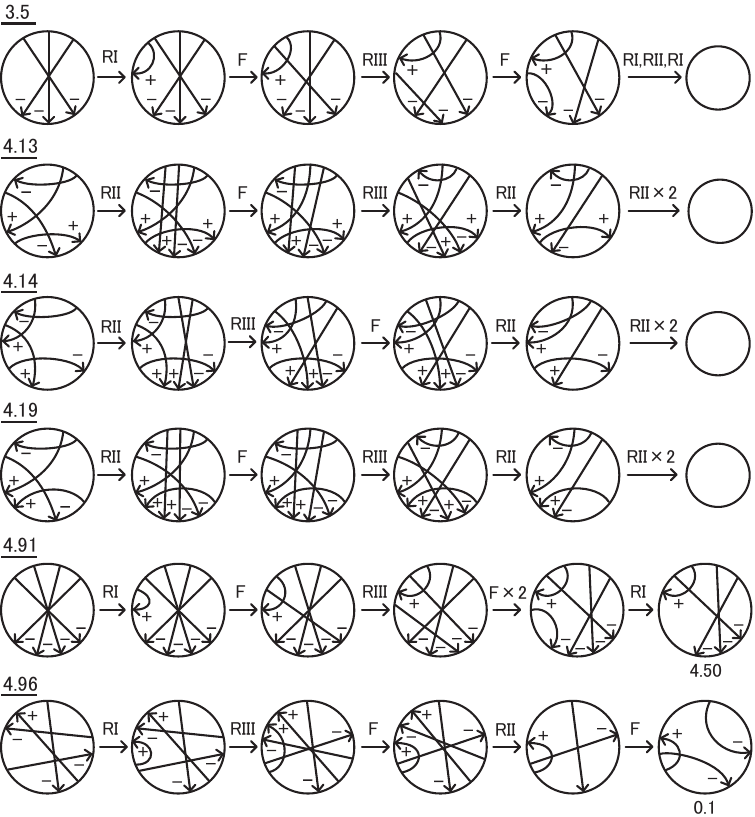}
\end{center}
\caption{Sequences of moves for the knots in Table~\ref{tab:exact}.}
\label{table1}
\end{figure}

For the knots $3.5$, $4.13$, $4.14$, $4.19$, $4.91$, and $4.96$, corresponding sequences of moves are shown in Figure~\ref{table1}; the lower bounds are given in \cite{CMG, S}.

It is easy to see that one forbidden move changes $4.78$ into $3.5$, $4.86$ into $4.19$, and $4.87$ into $4.78$. Therefore, the exact values for $4.78$, $4.86$, and $4.87$ follow.

We also obtain improved upper bounds for the forbidden unknotting numbers of several virtual knots. The results are summarized in Table~\ref{tab:bounds}.

\begin{table}[htbp]
\centering
\caption{Improved bounds for forbidden unknotting numbers.}
\label{tab:bounds}
\begin{tabular}{cc}
\hline
Virtual knot & Improved bound for $u_F$ \\
\hline
$3.6$   & $1 \leq u_F \leq 3$ \\
$4.65$  & $2 \leq u_F \leq 3$ \\
$4.92$  & $3 \leq u_F \leq 4$ \\
$4.94$  & $1 \leq u_F \leq 4$ \\
$4.95$  & $3 \leq u_F \leq 4$ \\
$4.100$ & $4 \leq u_F \leq 5$ \\
$4.103$ & $3 \leq u_F \leq 4$ \\
$4.104$ & $3 \leq u_F \leq 4$ \\
$4.105$ & $1 \leq u_F \leq 3$ \\
$4.107$ & $1 \leq u_F \leq 3$ \\
$4.108$ & $1 \leq u_F \leq 3$ \\
\hline
\end{tabular}
\end{table}

\begin{figure}[htb]
\begin{center}
\includegraphics{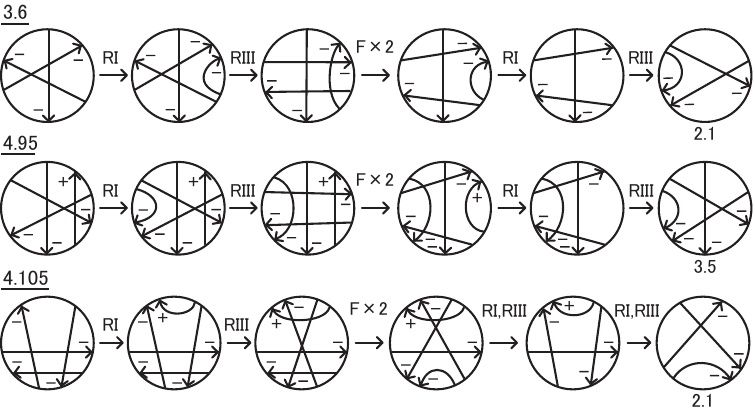}
\end{center}
\caption{Sequences of moves for the knots in Table~\ref{tab:bounds}.}
\label{table2}
\end{figure}

For the knots $3.6$, $4.95$, and $4.105$, corresponding sequences of moves are shown in Figure~\ref{table2}.

It is easy to see that one forbidden move deforms $4.65$ into $4.96$, $4.92$ into $4.78$, and $4.100$ into $4.94$. Therefore, the corresponding upper bounds follow.

Moreover, it is easy to see that $4.94$ can be deformed into $4.15$, $4.103$ into $4.85$, $4.104$ into $4.86$, $4.107$ into $4.14$, and $4.108$ into $4.13$ by a forbidden detour move. Since a forbidden detour move can be realized by two forbidden moves \cite{K,N}, the corresponding upper bounds follow.

\section*{Acknowledgments}
This work is supported by Hujukai, Iwanami-shoten.

\section*{Tool Use}

The author used Microsoft Copilot to assist with English grammar checking and language editing. All mathematical content was developed and verified by the author.

\end{document}